\documentclass[12pt,letterpaper]{article}

\usepackage[T1]{fontenc}
\usepackage[utf8]{inputenc}
\usepackage{lmodern}
\usepackage[letterpaper,margin=1in]{geometry}
\usepackage{amsmath,amssymb,amsthm,mathtools}
\usepackage{microtype}
\usepackage{cite}
\usepackage{xcolor}
\usepackage{authblk}
\usepackage[hidelinks]{hyperref}

\hypersetup{
  pdftitle={A Proof of the K\'ezdy--Snevily Conjecture},
  pdfauthor={Jianfeng Hou, Caiyun Hu, and Hezhi Wang},
  pdfsubject={Distinct sums in cyclic groups},
  pdfkeywords={distinct sums modulo n, cyclic groups, partial permutations}
}

\allowdisplaybreaks
\newtheorem{theorem}{Theorem}[section]
\newtheorem{lemma}[theorem]{Lemma}
\newtheorem{corollary}[theorem]{Corollary}

\newcommand{\Zn}{\mathbb Z_n}

\newcommand{\cO}{\Omega}

\title{\bfseries A Proof of the K\'ezdy--Snevily Conjecture}

\author[1]{Jianfeng Hou%
  \thanks{Email: \texttt{jfhou@fzu.edu.cn}}}

\author[1]{Caiyun Hu%
  \thanks{Email: \texttt{hucaiyun.fzu@gmail.com}}}

\author[1]{Hezhi Wang%
  \thanks{Email: \texttt{wanghezhi128@gmail.com}}}

\affil[1]{Center for Discrete Mathematics, Fuzhou University, Fujian, China}
\date{\today}
\begin{document}
\maketitle

\vspace{-10pt}
\begin{abstract}
For $1\le k<n$, let $a_1,\ldots,a_k$ be elements of the cyclic group $\Zn$, with repetitions allowed. We prove that there is a permutation $\pi\in S_k$ such that the residues $i+a_{\pi(i)}$, $1\le i\le k$, are pairwise distinct, resolving a conjecture of K\'ezdy and Snevily.
\end{abstract}


\vspace{0.45em}

\section{Introduction}

For an integer $n\geq 2$, let $\mathbb Z_n=\mathbb Z/n\mathbb Z$, where
$\mathbb Z$ denotes the set of integers. Motivated by a question of
Snevily~\cite{Snevily}, K\'ezdy and Snevily~\cite{KezdySnevily}
formulated the following conjecture: for every $1\leq k<n$ and every
sequence $a_1,\ldots,a_k\in\mathbb Z_n$, with repetitions allowed,
there is a permutation $\pi\in S_k$ such that
$a_{\pi(i)}+i$, $1\leq i\leq k$, are pairwise distinct in $\mathbb Z_n$. In fact, before the conjecture was formulated, Alon~\cite[Theorem~1.2]{Alon}
had already proved the prime-order case in a stronger form using the
Combinatorial Nullstellensatz, a polynomial method that has since become a
fundamental tool in combinatorics.

For general $n$, K\'ezdy and Snevily~\cite{KezdySnevily}
proved the conjecture when $2k\leq n+1$, and observed that
the case $k=n-1$ follows from Hall's theorem on permutations
in finite abelian groups~\cite{Hall}. Sun and Yeh~\cite{SunYeh}
later gave an alternative proof for the range $2k\leq n+1$
using restricted sumsets. In a different direction,
Dasgupta, K\'arolyi, Serra, and Szegedy~\cite{DKSS}
extended Alon's theorem to cyclic groups of order $p^\alpha$,
establishing the same conclusion for $k<p$.

A related problem, known as the  Snevily conjecture~\cite{Snevily},
concerns pairing two subsets of an odd-order finite abelian group
so that all pairwise sums are distinct. It was proved by
Arsovski~\cite{Arsovski}. In particular, this result establishes
the K\'ezdy--Snevily conjecture for odd $n$ when
$a_1,\ldots,a_k$ are pairwise distinct.

More recently, M\"uyesser and Pokrovskiy~\cite[Theorem~1.4]{MuyesserPokrovskiy}
used the absorption method to characterize when sufficiently large
square submatrices of finite abelian group addition tables admit
a transversal. This yields the K\'ezdy--Snevily conjecture for
sufficiently large $k$ when $a_1,\ldots,a_k$ are pairwise distinct.
They also restated the conjecture as Problem~7.5 and noted that
the general case remained open.

Our main result resolves the K\'ezdy--Snevily conjecture in full generality.

\begin{theorem}\label{thm:main}
Let $n\ge2$ and $1\le k<n$. For every sequence $a_1,\ldots,a_k\in\Zn$, with repetitions allowed, there is a permutation $\pi\in S_k$ such that
\[
  1+a_{\pi(1)},\ 2+a_{\pi(2)},\ \ldots,\ k+a_{\pi(k)}
\]
are pairwise distinct in $\Zn$.
\end{theorem}

Unlike the previous approaches based on polynomial methods or
absorption, our proof is purely combinatorial. It starts with
Hall's theorem, which gives distinct residues
$x_1,\ldots,x_k$ such that $x_i+a_i$, $1\leq i\leq k$,
are also pairwise distinct. The difficulty is that the
$x_i$ need not be the prescribed residues $1,\ldots,k$.
We overcome this by repeatedly modifying the pairs
$(x_i,x_i+a_i)$ while preserving their differences, until
the unused residues form a consecutive cyclic interval.

\section{Preliminaries}\label{sec:preliminaries}

Throughout the paper, arithmetic in $\Zn$ is performed modulo~$n$.
Whenever an ordering or an integer sum or difference of residues
is needed, we use their standard representatives in
$\{0,\ldots,n-1\}$. For $D\subseteq\Zn$, a \emph{partial permutation} on $D$ is an
injective map $f\colon D\to\Zn$.  For any $X\subseteq D$,
write $f(X)=\{f(x):x\in X\}$. For each $x\in D$, we call
$f(x)-x$ the \emph{displacement} of $x$ under $f$ and write $\Delta(f)=\{\!\{f(x)-x:x\in D\}\!\}$
for the multiset of displacements. We call the elements of
\[
    S(f):=\Zn\setminus D
    \quad\text{and}\quad
    T(f):=\Zn\setminus f(D)
\]
the \emph{source holes} and \emph{target holes} of $f$,
respectively. For $c\in\Zn$, write
$D+c=\{x+c:x\in D\}$. The \emph{translate} of $f$ by $c$ is the partial
permutation $f_c\colon D+c\to\Zn$ defined by $f_c(x+c)=f(x)+c$ for every
$x\in D$. 
Clearly, $\Delta(f_c)=\Delta(f)$. A \emph{cyclic interval} of length $k$ is a subset of $\Zn$
of the form $\{c,c+1,\ldots,c+k-1\}$ for some $c\in\Zn$.

To realize a prescribed multiset of displacements on an initial domain, we use the following form of Hall's theorem.

\begin{theorem}[Hall~\cite{Hall}]\label{thm:hall}
Let $G=\{x_1,\ldots,x_n\}$ be a finite abelian group of order $n$, and let $b_1,\ldots,b_n\in G$, with repetitions allowed. There is a permutation $\pi\in S_n$ such that the sums $x_i+b_{\pi(i)}$, $1\le i\le n$, run through $G$ exactly once if and only if
\[
  b_1+\cdots+b_n=0,
\]
where the sum is in $G$. For $G=\Zn$, this means $b_1+\cdots+b_n\equiv0\pmod n$.
\end{theorem}

\begin{corollary}\label{cor:initial}
Let $k<n$ and let $a_1,\ldots,a_k\in\Zn$, with repetitions allowed. There are distinct $x_1,\ldots,x_k\in\Zn$ such that the sums $x_i+a_i$, $1\le i\le k$, are pairwise distinct in $\Zn$.
\end{corollary}

\begin{proof}
To obtain $n$ terms with sum zero in $\Zn$, set $b_i=a_i$ for $1\le i\le k$, $b_i=0$ for $k<i<n$, and $b_n=-\sum_{i=1}^k a_i$. Apply Theorem~\ref{thm:hall}, and let $x_i$ be the element paired with the $i$th term $b_i$. Then all  $x_i$ are distinct, and $x_i+a_i$ are pairwise distinct in $\Zn$ for $1\le i\le k$.
\end{proof}

\section{Proof of Theorem~\ref{thm:main}}\label{sec:main-proof}

In this section, we prove Theorem~\ref{thm:main}.  Let $A$ be the multiset of the terms $a_1,\ldots,a_k$.
By Corollary~\ref{cor:initial}, there exists a partial permutation
$f$ with $\Delta(f)=A$. Since translation preserves the displacement
multiset, the key step in proving Theorem~\ref{thm:main} is to
find a partial permutation $f'$ with $\Delta(f')=A$ such that
$S(f')$ is a cyclic interval. The following lemma shows how to introduce a prescribed source hole
and remove a prescribed target hole simultaneously, while preserving
the displacement multiset.

\begin{lemma}\label{lem:reflection}
Let $f\colon D\to\Zn$ be a partial permutation. For every
$r\in D$ and $t\in T(f)$, there exist $w\in S(f)$ with
$t+r-w\in f(D)$ and a partial permutation
$f'\colon D'\to\Zn$, where $D'=(D\setminus\{r\})\cup\{w\}$,
such that $\Delta(f')=\Delta(f)$ and
\begin{equation}\label{eq:hole-exchange}
  S(f')=(S(f)\setminus\{w\})\cup\{r\},\qquad
  T(f')=(T(f)\setminus\{t\})\cup\{t+r-w\}.
\end{equation}
\end{lemma}

\begin{proof}
Fix $r\in D$ and $t\in T(f)$.  We construct $f'$ by replacing
a sequence of pairs of $f$ so that $r$ becomes a source hole,
$t$ is no longer a target hole, and each replacement
preserves the corresponding displacement.

Set $r_0=r$ and $t_0=t$. Whenever $r_i\in D$, define
\begin{equation}\label{def:ri+ti-all-i}
    t_{i+1}=f(r_i)
    \quad\text{and}\quad
    r_{i+1}=t_i-(t_{i+1}-r_i).
\end{equation}
By construction, we have $t_i-r_{i+1}=t_{i+1}-r_i=f(r_i)-r_i$. This means that  the new pair $(r_{i+1},t_i)$ has the same displacement
as the original pair $(r_i,f(r_i))$. 
If $r_{i+1}\in D$, we continue with the pair
$(r_{i+1},f(r_{i+1}))$; otherwise, the recursion stops.\\

We show that the recursion terminates at a source hole.  Indeed, by the recursive definitions, we have 
\begin{equation}\label{eq:ri+ti=c-all-i}
   r_{i+1}+t_{i+1}=r_i+t_i=r+t. 
\end{equation}
Setting $c=r+t$, we obtain $ r_{i+1}=c-f(r_i)$
whenever $r_i\in D$. Suppose that $r_j$ is the first repeated
term, with $r_j=r_i$ for some $0\leq i<j$.
If $i=0$, then
\[
    f(r_{j-1})=c-r_j=c-r=t,
\]
contrary to $t\notin f(D)$. Otherwise, by \eqref{def:ri+ti-all-i} and \eqref{eq:ri+ti=c-all-i}, we have 
\[
    c-f(r_{i-1})=r_i=r_j=c-f(r_{j-1}).
\]
This together with the injectivity of $f$ yields $r_{i-1}=r_{j-1}$,
contradicting the choice of $j$. Thus, the terms $r_0,r_1,\ldots$ are pairwise distinct.
Since $D$ is finite, the recursion must terminate at some
$r_\ell\in S(f)$, with $r_0,\ldots,r_{\ell-1}\in D$.

Set $w=r_\ell$ and $D'=(D\setminus\{r\})\cup\{w\}$.
Define $f'\colon D'\to\Zn$ by
\[
    f'(x)=
    \begin{cases}
        t_i, & \text{if } x=r_{i+1}
                     \text{ for some } 0\leq i<\ell,\\
        f(x), & \text{if } x\in D\setminus
                     \{r_0,\ldots,r_{\ell-1}\}.
    \end{cases}
\]
Since $r_0,\ldots,r_\ell$ are pairwise distinct,
$f'$ is well defined. Moreover, since $t_0=t\notin f(D)$
and $t_{i+1}=f(r_i)$ for $0\leq i<\ell$, the injectivity
of $f$ implies that $f'$ is also injective.
Thus $f'$ is a partial permutation on $D'$.

For each $0\leq i<\ell$, by the definitions of $f'$ and $r_{i+1}$,
we have
\[
    f'(r_{i+1})-r_{i+1}
    =t_i-r_{i+1}
    =f(r_i)-r_i.
\]
This together with  $f'(x)=f(x)$ for all
$x\in D\setminus\{r_0,\ldots,r_{\ell-1}\}$ yields $\Delta(f')=\Delta(f)$.

It remains to verify~\eqref{eq:hole-exchange}.
By the definition of $D'$, we have
\[
    S(f')=\Zn\setminus D'
    =(S(f)\setminus\{w\})\cup\{r\}.
\]
Since $t_{i+1}=f(r_i)$ for $0\leq i<\ell$,
the definition of $f'$ gives
\[
\begin{aligned}
    f'(D')
    =\bigl(f(D)\setminus\{t_1,\ldots,t_\ell\}\bigr)
      \cup\{t_0,\ldots,t_{\ell-1}\}
    =(f(D)\setminus\{t_\ell\})\cup\{t\}.
\end{aligned}
\]
Recall that $r_\ell+t_\ell=r+t$ and $r_\ell=w$. We have $ t_\ell=t+r-w\in f(D)$. 
Consequently,
\[
    T(f')=\Zn\setminus f'(D')
    =(T(f)\setminus\{t\})\cup\{t+r-w\},
\]
as required.
\end{proof}

In Lemma~\ref{lem:reflection}, we may prescribe $r$ and $t$,
but not $w$. Thus, it is not clear how to use the exchange
to make the source holes consecutive. To overcome this
difficulty, we analyze the effect of the exchange on a
weighted sum of the target holes.  For a $q$-element set $T\subseteq\Zn$ with standard
representatives $t_1>\cdots>t_q$, we identify $T$ with
$\{t_1,\ldots,t_q\}$ and set
\[
  F(T)=\sum_{i=1}^q i\,t_i\in\mathbb Z.
\]
The following lemma estimates the change in $F(T)$
when one element of $T$ is replaced.

\begin{samepage}
\begin{lemma}\label{lem:rank}
Let $T$ be a set of $q$ integers in $\{0,\ldots,n-1\}$, and let $x$ be the $j$th largest element of $T$, where $1\le j\le q$. For $y\in\{0,\ldots,n-1\}\setminus T$, set $T'=(T\setminus\{x\})\cup\{y\}$ and take \mbox{$d=y-x$ in~$\mathbb Z$}. Then
\setlength{\abovedisplayskip}{\abovedisplayshortskip}
\setlength{\belowdisplayskip}{\belowdisplayshortskip}
\begin{equation}\label{eq:rank-shift}
  F(T')-F(T)=jd-z,\qquad 0\le z\le\binom{|d|}{2},
\end{equation}
where $z$ is the sum of $|y-u|$ over all $u\in T$ strictly between $x$ and $y$.
\end{lemma}
\end{samepage}

\begin{proof}
Let  $T=\{t_1,\cdots,t_q\}$ with $t_1>\cdots>t_q$. Note that each $t_i$ is the smaller element
of exactly $i-1$ pairs in $\binom{T}{2}$. This means 
\[
    \sum_{\{u,v\}\in\binom{T}{2}}\min\{u,v\}
    =\sum_{i=1}^q(i-1)t_i.
\]
Consequently,
\begin{equation}\label{eq:pair-sum}
    F(T)=\sum_{i=1}^q i\,t_i
    =\sum_{u\in T}u+
    \sum_{\{u,v\}\in\binom{T}{2}}\min\{u,v\}.
\end{equation}

Applying~\eqref{eq:pair-sum} to $T$ and $T'$, we cancel the terms
involving only elements of $T\setminus\{x\}$ and obtain
\[
  F(T')-F(T)=d+\sum_{u\in T\setminus\{x\}}
  \bigl(\min\{y,u\}-\min\{x,u\}\bigr).
\]
The difference $\min\{y,u\}-\min\{x,u\}$ equals $y-x=d$ if $u$ is larger
than both $x$ and $y$, and $u-u=0$ if $u$ is smaller than both.
Let $U$ consist of the elements of $T$ strictly between $x$ and $y$.
For $u\in U$, we have
\[
  \min\{y,u\}-\min\{x,u\}=
  \begin{cases}
    u-x=d-|y-u|, & x<u<y,\\
    y-u=-|y-u|, & y<u<x.
  \end{cases}
\]
Each of the $j-1$ elements of $T$ larger than $x$ contributes a term
$d$, and each $u\in U$ contributes a term $-|y-u|$. Let 
$z=\sum_{u\in U}|y-u|$. Then 
\[
  F(T')-F(T)=d+(j-1)d-z=jd-z.
\]
Moreover, for $u\in U$, $|y-u|$ are distinct integers in $\{1,\ldots,|d|-1\}$. 
Consequently, $0\le z\le\sum_{r=1}^{|d|-1}r=\binom{|d|}{2}$.
\end{proof}

Using Lemmas~\ref{lem:reflection} and~\ref{lem:rank}, we next
show that there exists a partial permutation $f$ with the
same displacement multiset such that $S(f)$ is a cyclic
interval.

\begin{lemma}\label{lem:compression}
Let $f_0:D_0\to\Zn$ be a partial permutation with $|D_0|=k<n$. For every cyclic interval $I\subseteq\Zn$ of length $k$, there exists a partial permutation $f:I\to\Zn$ such that $\Delta(f)=\Delta(f_0)$.
\end{lemma}

\begin{proof}

Let $A=\Delta(f_0)$ and $q=n-k$. It suffices to find a partial
permutation $f$ with $\Delta(f)=A$ and $S(f)=\{0,\ldots,q-1\}$.
In this case, we have $f\colon\{q,\ldots,n-1\}\to\Zn.$
For any cyclic interval $I=\{a,a+1,\ldots,a+k-1\}\subseteq\Zn$,
define a partial permutation $g\colon I\to\Zn$ by
\[
    g(x)=f(x-a+q)+a-q
    \qquad\text{for all }x\in I.
\]
Then $ g(x)-x=f(x-a+q)-(x-a+q),$ which implies $\Delta(g)=\Delta(f)=A$, as required.

Let $\cO_A$ be the finite set of all partial permutations
$f\colon D\to\Zn$ with $D\subseteq\Zn$, $|D|=k$,
and $\Delta(f)=A$. Then $f_0\in\cO_A$. Choose $f_*\in\cO_A$ such that
\begin{equation}\label{DEF:s=sum-S-f*}
    s:=\sum_{h\in S(f_*)}h
    =\min_{f\in\cO_A}\sum_{h\in S(f)}h,    
\end{equation}
where the sums are taken in $\mathbb Z$.
It remains to show that $S(f_*)=\{0,\ldots,q-1\}$.

We first show that $0\in S(f_*)$. Indeed, if $0\notin S(f_*)$, let $g$ be the translate of $f_*$ by $-1$. Then
$\Delta(g)=\Delta(f_*)=A$ and $S(g)=\{h-1:h\in S(f_*)\}.$ Thus, $\sum_{h\in S(g)}h=s-q$, 
contradicting the minimality of $s$.

It remains to show that $\{1,\ldots,q-1\}\subseteq S(f_*)$.
Suppose otherwise, and let $b$ be the smallest element of
$\{1,\ldots,q-1\}\setminus S(f_*)$. Then $b\ge1$. Let $R=S(f_*)\cap\{b+1,\ldots,n-1\}$. Using $|S(f_*)|=q$, we have 
\begin{equation}\label{EQ:def-D-f*-size-R}
    S(f_*)=\{0,\ldots,b-1\}\cup R,  \qquad |R|=q-b>0. 
\end{equation}
For $1\le j\le b$, let $S_j:=\bigl(\{0,\ldots,b\}\setminus\{j\}\bigr)\cup R$. Then $S_b=S(f_*)$ and $S_j=(S_b\cup\{b\})\setminus\{j\}$. This together with \eqref{DEF:s=sum-S-f*} gives 
\begin{equation}\label{eq:family-hole-sum}
  \sum_{h\in S_j}h=s+b-j\ge s.
\end{equation}

Let $\mathcal P$ be the finite set $\{(j,f):1\le j\le b,\ f\in\cO_A,\ S(f)=S_j\}$. Then $(b,f_*)\in \mathcal P$, so $\mathcal P$ is nonempty.  Choose $(j,f)\in\mathcal P$ maximizing
\begin{equation}\label{eq:potential}
  \Phi(j,f):=2F(T(f))+j^2.
\end{equation}
It follows from $S(f)=S_j$ that $j$ is the unique element of $\{0,\ldots,b\}$ outside $S(f)$. Let $t_j$ be the $j$th largest element of $T(f)$,
which exists since $1\le j\le b<q$.
Applying Lemma~\ref{lem:reflection} with $r=j$ and
$t=t_j$, we obtain $f'\in\cO_A$ and $w\in S_j$ such that
\[
    S(f')=(S_j\setminus\{w\})\cup\{j\}.
\]
By \eqref{eq:family-hole-sum}, we have
\begin{equation}\label{eq:sum-S-f'}
\sum_{h\in S(f')}h=(s+b-j)-w+j=s+b-w
\end{equation}

We claim that  $(w,f')\in\mathcal P$. Indeed, since $f'\in\cO_A$, it remains
to verify $1\le w\le b$ and $S(f')=S_w$. Recall that $w\in S_j
    =\bigl(\{0,\ldots,b\}\setminus\{j\}\bigr)\cup R$. 
If $w\in R$, then $w>b$, and by~\eqref{eq:sum-S-f'}, $\sum_{h\in S(f')}h<s$, 
contradicting the minimality of $s$. If $w=0$, then $0\notin S(f')$. Let $g$ be the translate
of $f'$ by $-1$. Then $g\in\cO_A$ and 
\[
    \sum_{h\in S(g)}h
    =\sum_{h\in S(f')}(h-1)
    =s+b-q<s,
\]
where the last inequality follows from \eqref{EQ:def-D-f*-size-R}. 
This again contradicts the minimality of $s$. Thus, $w\in\{1,\ldots,b\}\setminus\{j\}$. 
By~\eqref{eq:hole-exchange} and the definition of $S_w$, $S(f')=S_w.$ This means $(w,f')\in\mathcal P$.

By the choice of $(j,f)$,
we have
\begin{equation}\label{eq:potential-maximality}
    \Phi(w,f')\leq\Phi(j,f).
\end{equation}
We now show that $\Phi(w,f')>\Phi(j,f)$, contradicting \eqref{eq:potential-maximality}.
Note that by the second identity in~\eqref{eq:hole-exchange}, we have 
\[
    T(f')=(T(f)\setminus\{t_j\})\cup\{t_j+j-w\},
\]
where the addition is taken in $\Zn$.

Let $x$ be the standard representative of $t_j$, and set
$d=j-w$ and $y=x+d$ in $\mathbb Z$.
Since $x$ is the $j$th largest element among the $q$ standard
representatives of $T(f)$, we have $ q-j\leq x\leq n-j.$
This together with $1\leq w\leq b<q$  gives
\[
    1\leq q-w\leq y=x+j-w\leq n-w\leq n-1.
\]
Thus $y$ is the standard representative of $t_j+j-w$.
Identifying the elements of $T(f)$ and $T(f')$ with their
standard representatives, we have
\[
    T(f')=(T(f)\setminus\{x\})\cup\{y\},
\]
where $y\notin T(f)$ by Lemma~\ref{lem:reflection}.
Applying Lemma~\ref{lem:rank}, we obtain
\[
    F(T(f'))-F(T(f))=jd-z,
    \qquad 0\leq z\leq\binom{|d|}{2}.
\]
By~\eqref{eq:potential} and the fact that $w=j-d$,
we have
\begin{align*}
    \Phi(w,f')-\Phi(j,f)
    &=2\bigl(F(T(f'))-F(T(f))\bigr)+w^2-j^2\\
    &=2(jd-z)+(j-d)^2-j^2\\
    &=d^2-2z\\
    &\geq d^2-2\binom{|d|}{2}\\
    &=|d|>0,
\end{align*}
where the last inequality follows from $w\ne j$. This completes the proof. 
\end{proof}

We now prove Theorem~\ref{thm:main}.

\begin{proof}[Proof of Theorem~\ref{thm:main}]
Let $A$ be the multiset of the terms $a_1,\ldots,a_k$, and put $I=\{1,\ldots,k\}$. By Corollary~\ref{cor:initial}, there exist distinct $x_1,\ldots,x_k\in\Zn$ such that the sums $x_i+a_i$ are pairwise distinct in $\Zn$ for $1\le i\le k$. Set $D_0=\{x_1,\ldots,x_k\}$ and define  $f_0:D_0\to\Zn$ by letting $f_0(x_i)=x_i+a_i$  for $1\le i\le k$. Then $f_0$  is a partial permutation  with $\Delta(f_0)=A$.
Applying Lemma~\ref{lem:compression} to $f_0$ and  $I$ gives a partial permutation $f: I\to\Zn$ with $\Delta(f)=A$. We choose $\pi\in S_k$ with $a_{\pi(i)}=f(i)-i$ for every $i\in I$. Then $i+a_{\pi(i)}$ are the
values $f(i)$ for $1\le i\le k$, which are pairwise distinct in $\Zn$ by the injectivity
of $f$.
\end{proof}

\noindent\textbf{Remark.}
\begin{itemize}

\item The restriction $k<n$ in Theorem~\ref{thm:main} is sharp. Indeed, if a sequence $a_1,\ldots,a_n\in\Zn$, with repetitions allowed,  admits a permutation $\pi\in S_n$
for which $i+a_{\pi(i)}$, $1\le i\le n$, are pairwise
distinct, then  $\{i+a_{\pi(i)}: 1\le i\le n\}=\Zn$. This means that 
\[
  \sum_{i=1}^n a_i
  =\sum_{i=1}^n\bigl(i+a_{\pi(i)}\bigr)-\sum_{i=1}^n i
  =0.
\]
In particular, taking $a_1=1$ and $a_2=\cdots=a_n=0$ gives $\sum_{i=1}^n a_i=1$, a contradiction.

\end{itemize}

\section*{Acknowledgments}

J.~H. was supported by the National Key R\&D Program of China (No.~2023YFA1010202).

\section*{Declaration on the use of generative AI}

During the preparation of this manuscript, the authors used generative AI to assist in checking calculations and revising the language and exposition. The authors reviewed and edited the AI-assisted material and take full responsibility for the content of the manuscript.

\end{document}